\documentclass[12pt]{article}
\usepackage{amsmath}
\usepackage{amssymb}
\usepackage{latexsym}
\usepackage{amsthm}
\usepackage{tikz}
\usepackage{tabularx}
\usepackage{booktabs}
\usepackage{mathtools}
\usepackage{mathrsfs}
\usepackage{enumitem}
\usetikzlibrary{calc}
\usepackage{xcolor} 
\usepackage{ytableau}
\usepackage{graphicx}
\usepackage{algorithm,algorithmic}
\usepackage[margin=1in]{geometry}
\usepackage[T1]{fontenc}
\usepackage{lmodern}
\usepackage[pagebackref,colorlinks,
linkcolor=red,
anchorcolor=blue,
citecolor=green]{hyperref}
\usepackage[nameinlink,noabbrev,capitalize]{cleveref}
\usepackage[sort,compress,numbers]{natbib}

\newtheorem{thm}{Theorem}[section]
\newtheorem{lem}[thm]{Lemma}
\newtheorem{prop}[thm]{Proposition}
\newtheorem{cor}[thm]{Corollary}
\newtheorem{conj}[thm]{Conjecture}
\newtheorem{rem}[thm]{Remark}

\newtheorem{prob}[thm]{Problem}

\begin{document}
\begin{center}
{\large \bf A Matroid Approach to the Magic Positivity of Generalized Permutohedra}
\end{center}

	\begin{center}
  Feihu Liu$^{1}$, Xin-Bei Liu$^{2}$, Xue Yan$^{3}$ and Chen Zhang$^{4}$\\[6pt]
  $^{1,2,4}$ Center for Combinatorics, LPMC\\
  Nankai University, Tianjin 300071, PR China\\[6pt]
  $^{3}$ College of Mathematics and Physics\\
  China Three Gorges University, Yichang 443002, PR China\\[6pt]
  
  Email: $^{1}$\texttt{liufeihu7476@163.com},
  $^{2}$\texttt{lxb@mail.nankai.edu.cn},\\
  $^{3}$\texttt{yanxueyx@126.com},
  $^{4}$\texttt{ch\_enz@163.com}
\end{center}
\noindent\textbf{Abstract.}
Li recently gave a sufficient condition for the magic positivity
of Snapper polynomials, which are associated with matroids and
lattice generalized permutohedra, in terms of their dragon
Hall--Rado polymatroids.
When the matroid is Boolean, the Snapper polynomial reduces
to the Ehrhart polynomial.
In this paper, we first express the magic transforms of Snapper
polynomials in terms of weighted $h$-polynomials of matroid
independence complexes. This expansion yields a sufficient condition for magic positivity of Snapper polynomials.
Consequently, we give another proof of the magic positivity
of two-parameter parking-function polytopes, with one exception.
We next consider $\mathbf{y}$-generalized permutohedra associated
with multisets of flats of a matroid that are of generalized preorder type.
In this case, we prove that the corresponding Snapper polynomials
are magic positive when the defining parameters are positive.
As applications, we establish the magic positivity of weighted preorder polytopes,
thereby confirming a conjecture of Athanasiadis and Chapoton
and recovering the corresponding result for Pitman--Stanley
polytopes. Finally, we give a sufficient condition for the magic positivity
of weighted analogues of graph associahedra and establish
their magic positivity in the case of forests.
We also propose two conjectures.
\vspace{5pt}

\noindent \textbf{AMS Classification 2020:} 05A15, 05B35, 52B20, 52B05

\vspace{3pt}

\section{Introduction}
A \emph{lattice polytope} is the convex hull of finitely many points of $\mathbb{Z}^N$. 
Let $P\subset\mathbb{R}^N$ be a $d$-dimensional lattice polytope.
For $t\in\mathbb{N}$, its \emph{lattice point enumerator}
$$L_P(t)=|tP\cap \mathbb{Z}^N|$$
counts the number of integer points in the $t$-th dilation $tP = \{ t\alpha : \alpha \in P \}$ of $P$.
Ehrhart~\cite{Ehrhart62,BeckRobins} proved that the function $L_P(t)$ is a polynomial in $t$ of degree $d$ with constant term $1$.
This polynomial is called the \emph{Ehrhart polynomial} of $P$.

One can find a polynomial $h_P^{*}(x)$ of degree at most $d$ such that
$$1+\sum_{t\geq 1}L_P(t)x^t=\frac{h_P^{*}(x)}{(1-x)^{d+1}}.$$
The polynomial $h_P^{*}(x)$ is often called the \emph{$h^*$-polynomial} of $P$.
Stanley~\cite{Stanleyh-polynomial} proved that the coefficients of the $h^*$-polynomial are nonnegative integers.

A lattice polytope $P$ is said to be \emph{Ehrhart positive} if all coefficients of $L_P(t)$ are non-negative.
Ehrhart positivity has been studied extensively; we refer to the classic survey by Liu~\cite{FuLiu19}.
The term \emph{magic positivity} was introduced by
Ferroni and Higashitani~\cite{Ferroni23}
for a stronger property than Ehrhart positivity.
The \emph{magic transform} of a polynomial $f(t)$ of degree $d$
is defined by
\begin{align*}
  C_f(z)&=(1-z)^d f\left(\frac{z}{1-z}\right).
\end{align*}
We say that $f(t)$ is \emph{magic positive} if $C_f(z)$
has nonnegative coefficients or, equivalently, if
\begin{align*}
  f(t)&=\sum_{i=0}^d a_i t^i(t+1)^{d-i},
\end{align*}
where $a_i\ge 0$ for $0\le i\le d$.
A lattice polytope $P$ is called \emph{magic positive}
if its Ehrhart polynomial $L_P(t)$ has this property.

Recently, the magic positivity of lattice polytopes
has attracted considerable attention.
An important reason is that, by a result of
Br\"and\'en~\cite{Branden06}, the $h^*$-polynomial of a magic positive lattice polytope is real-rooted.
Hence its coefficient sequence is log-concave and unimodal.
For example, Avila, Ferroni and Morales \cite{A-F-M-2026-1} proved that Pitman--Stanley polytopes with positive
defining parameters are magic positive. 
Liu and Zhang \cite{L-Z-2026} obtained a sufficient condition for a partial permutohedron to be magic positive. 
In particular, they proved that the classical parking function polytope in dimension at least three is magic positive.
Subsequently, Hill, Luo, Trinh and Vindas-Mel\'endez \cite{H-L-T-V-2026} established the magic positivity of the two-parameter family of generalized parking function polytopes, with one exceptional case.
In addition, the magic positivity of other classes of polytopes has been studied: zonotopes~\cite{BeckJM} (also see \cite{Ferroni23}), Stasheff polytopes~\cite{KonoikeFPSAC}, certain cyclic polytopes~\cite{KonoikeCyclic}, some arbor polytopes~\cite{A-X-Y-2026}, dilated polytopes~\cite{Konoike}, and the polar dual of every pseudo-symmetric simplicial reflexive polytope \cite{Ohsugi-Tsuchiya-2026}.

A widely studied class of polytopes is that of generalized permutohedra, introduced by Postnikov in \cite{P-2009}.
Let $E$ be a nonempty finite set. A \emph{generalized permutohedron} in $\mathbb R^E$ has the form
\begin{align*}
  P_E(\{z_I\})
  &=\left\{
    (t_i)_{i\in E}\in\mathbb R^E:
    \sum_{i\in E}t_i=z_E,\quad
    \sum_{i\in I}t_i\ge z_I
    \text{ for }\varnothing\ne I\subsetneq E
  \right\}
\end{align*}
where $z_I$ is a real number for each $I\subseteq E$. If the parameters $z_I$ take integer values, the generalized permutohedron is called a \emph{lattice generalized permutohedron}.
Let $\{e_i:i\in E\}$ be the standard basis of $\mathbb R^E$, and let $\Delta_I=\operatorname{conv}\{e_i:i\in I\}$
for $\varnothing\ne I\subseteq E$. Every lattice generalized permutohedron $P$ can be written uniquely as a signed Minkowski sum~\cite{A-B-D-2010}
\begin{align*}
  P_E(\{y_I\})=\sum_{\varnothing\ne I\subseteq E}y_I\Delta_I,
\end{align*}
where $y_I\in\mathbb Z$. The polytope $P_E(\{y_I\})$ is called a \emph{$\mathbf y$-generalized permutohedron}
when every $y_I$ is nonnegative. An equivalent definition of $\mathbf{y}$-generalized permutohedra is as follows.
Given a vector \(\mathbf{y} \in \mathbb{Z}_{\ge 0}^m\), and a bipartite graph \(H \subseteq K_{m,n}\) with no isolated vertices, the $\mathbf{y}$-generalized permutohedron associated with $H$ is defined by 
\begin{align*}
 P_H(\mathbf{y}) := y_1\Delta_{I_1} + \dots + y_m\Delta_{I_m},   
\end{align*}
where $I_i$ stands for the indices of all the neighbors of
left vertex $i$ in $H$, for $1\le i\le m$.

This naturally leads us to ask the following question, which was suggested by Ferroni and
Higashitani \cite[Section~4.5]{Ferroni23}.
\begin{prob}\label{Introd-Open-problem}
What is a necessary and sufficient condition for $\mathbf y$-generalized permutohedra to be magic positive? A weaker question is: under what conditions are $\mathbf y$-generalized permutohedra magic positive?
\end{prob}
Postnikov~\cite[Theorem 11.3]{P-2009} proved that the $\mathbf{y}$-generalized permutohedra are Ehrhart positive. However, such polytopes are not always magic positive.
Avila, Ferroni and Morales~\cite[Theorem 3.19]{A-F-M-2026-1} recently proved that if the parameters $y_i$ are sufficiently large then $\mathbf{y}$-generalized permutohedra are magic positive.
This yields a sufficient condition for Problem \ref{Introd-Open-problem}.

A polynomial closely related to the Ehrhart polynomial is the Snapper polynomial $\chi_{M,P}(q)$, associated with a loopless matroid $M$ on $E$ and a lattice generalized permutohedron $P\subseteq\mathbb R^E$. We recall its definition in
Section~\ref{sec:matroid-preliminaries}. When $M$ is Boolean, $\chi_{M,P}(q)$ coincides with the Ehrhart polynomial of $P$. Recently, Li~\cite[Theorems~1.1 and~6.6]{L-2026} proved that $\chi_{M,P}(q)$ is magic positive when
the line bundle class associated with $P$ is zonotopal or, more generally, saturated.
Motivated by Problem~\ref{Introd-Open-problem} and Li's results, we study the following problem posed by
Eur~\cite{E-2026}.
\begin{prob}[{\cite[Problem~14]{E-2026}}]\label{Int-problem-Snapper}
What is a necessary and sufficient condition for $\chi_{M,P}(q)$ to be magic positive? A weaker question is: under what conditions are $\chi_{M,P}(q)$ magic positive?
\end{prob}
Regarding the above problem, we obtain the following \textbf{main results}:
\begin{enumerate}
\item 
When $M$ is a loopless matroid and $P$ is a lattice generalized
permutohedron on its ground set, we derive a formula for the
magic transform of $\chi_{M,P}(q)$;
see Theorem~\ref{cor:snapper-decomposition}. 
Consequently, we obtain a sufficient condition for
Problem~\ref{Int-problem-Snapper}
(see Corollary~\ref{cor:snapper-positivity}) and one for
Problem~\ref{Introd-Open-problem}
(see Corollary~\ref{cor:ehrhart-positivity}).
As an application, we reprove the magic positivity of
two-parameter parking function polytopes, except in one
exceptional case.

\item When $M$ is a loopless matroid and $P$ is a $\mathbf{y}$-generalized permutohedron associated with a multiset of
flats of generalized preorder type and positive
integral weights, we obtain a formula
for the magic transform of $\chi_{M,P}(q)$ in terms of
products of polynomials with nonnegative coefficients,
thereby establishing its magic positivity (see Theorem~\ref{thm:preorder-snapper} and Corollary~\ref{cor:preorder-positivity}).
As an application,
we establish the magic positivity of weighted preorder
polytopes. This proves the conjecture of Athanasiadis and
Chapoton \cite[Conjecture~4.8]{A-C-2026}.
When the preorder is a total order, we recover the magic
positivity of Pitman--Stanley polytopes.

\item We obtain a sufficient condition for the magic
positivity of weighted analogues of graph associahedra
and establish their magic positivity in the case of forests;
see Propositions~\ref{prop:forest-associahedra} and~\ref{prop:graph-associahedra}. This yields two sufficient conditions for Problem~\ref{Introd-Open-problem}.
We also propose Conjectures~\ref{conj:graph-associahedra} and~\ref{conj:matroid-magic-positivity}
on the basis of computational evidence.
\end{enumerate}

The paper is organized as follows. In Section~\ref{sec:matroid-preliminaries}, we first recall
some basic definitions of matroid theory and some known
results on Snapper polynomials. We then give a general formula for the magic transform
of Snapper polynomials and some applications to
generalized parking-function polytopes.
In Section~\ref{sec 3}, we consider a class of $\mathbf{y}$-generalized permutohedra and investigate
the magic positivity of the corresponding Snapper polynomials using known results on transversal matroids. We then apply it to establish the magic positivity
of weighted preorder polytopes.
Finally, in Section~\ref{Section-GraphAssociahedra},
we apply the results of Section~\ref{sec 3} to weighted
analogues of graph associahedra and propose two
related conjectures.

\section{A key formula for Snapper polynomials} \label{sec:matroid-preliminaries}
We begin with some necessary background on matroids, Snapper polynomials, the dragon Hall--Rado condition and discrete polymatroids. The main result of this section is an expansion of the magic transform
of $\chi_{M,P}(q)$ in terms of the independent sets of matroids, based on the formula of Larson, Li, Payne and
Proudfoot~\cite[Corollary~7.5]{L-L-P-P-2024} and the properties of discrete polymatroids.
We conclude with sufficient conditions for magic positivity of $\chi_{M,P}(q)$ and an application to two-parameter parking-function polytopes.
\subsection{Snapper polynomials}
The origin of Snapper polynomials goes back to Snapper's work in 1959~\cite{S-1959}. He proved that the Euler characteristic of tensor powers of a line bundle on a normal projective scheme is a polynomial, later called the Snapper polynomial. In their study of the $K$-ring of an arbitrary loopless matroid, Larson, Li, Payne and Proudfoot~\cite{L-L-P-P-2024} defined its Snapper polynomial with respect to the corresponding
$K$-classes. When the matroid is realizable, this polynomial coincides with the geometrically defined Snapper polynomial.

We first recall some terminology from matroid theory; see Oxley~\cite{O-2011}. For $A\subset[n]$ write $|A|$ for the cardinality of $A$. A \emph{matroid} is a pair $M=(E,\mathcal I)$, where $E$ is a finite set and $\mathcal I$ is a collection of subsets of $E$, called \emph{independent sets}, satisfying the following conditions:
\begin{enumerate}
\item[(1)] \textbf{Nonempty property:}
$\emptyset\in\mathcal I$;
\item[(2)] \textbf{Hereditary property:}
If $I\in\mathcal I$ and $J\subseteq I$, then
$J\in\mathcal I$;
\item[(3)] \textbf{Augmentation property:}
If $I,J\in\mathcal I$ with $|I|<|J|$, then
there exists $e\in J\setminus I$ such that
$I\cup\{e\}\in\mathcal I$.
\end{enumerate}
There are some fundamental matroid constructions. For $S\subseteq E$, the \emph{restriction} of $M$ to $S$,
denoted by $M|S$, is the matroid on $S$ with independent sets
\begin{align*}
\mathcal I(M|S)=\{I\subseteq S:I\in\mathcal I(M)\}.
\end{align*}
The matroid $M|(E\setminus S)$ is called the \emph{deletion}
of $S$ from $M$ and is denoted by $M\setminus S$.
The \emph{dual matroid} of $M$, denoted by $M^*$, is the
matroid on $E$ whose bases are the complements of the bases of $M$.
The \emph{contraction} of $S$ from $M$, denoted by $M/S$,
is defined by $M/S=(M^*\setminus S)^*$.

The \emph{rank function} of $M$ is defined by
\begin{align*}
\operatorname{rk}_M(S)=\max\{|I|:I\subseteq S,\ I\in\mathcal I\},\qquad S\subseteq E.
\end{align*}
The rank of $M$ is $\operatorname{rk}_M(E)$ and is denoted by $\operatorname{rk}(M)$. A maximal independent set
is called a \emph{basis} of $M$.
For $S\subseteq E$, the \emph{closure} of $S$ is
\begin{align*}
\operatorname{cl}_M(S)
=\{e\in E:
\operatorname{rk}_M(S\cup\{e\})
=\operatorname{rk}_M(S)\}.
\end{align*}
A subset $F\subseteq E$ is called a \emph{flat} if $\operatorname{cl}_M(F)=F$. Equivalently, $F$ is maximal among subsets of $E$ having rank $\operatorname{rk}_M(F)$. The collection of flats of $M$ is denoted by $\mathcal L(M)$. An element $e\in E$ is a \emph{loop} if $\operatorname{rk}_M(\{e\})=0$. 
Unless otherwise stated, all matroids are assumed to be loopless throughout the paper.

We now return to Snapper polynomials. For every matroid $M$, Larson, Li, Payne and Proudfoot~\cite{L-L-P-P-2024}
defined $K(M)$ as the Grothendieck $K$-ring of vector bundles on the smooth toric variety associated with the Bergman fan of $M$, together with an Euler-characteristic map
\begin{align*}
\chi(M,-):K(M)\longrightarrow\mathbb Z.
\end{align*}
Let $P\subseteq\mathbb R^E$ be a lattice generalized permutohedron. The polytope $P$ determines a nef line bundle class $\mathcal L_P\in K(M)$. Following Li~\cite{L-2026}, the Snapper polynomial associated with $M$ and $P$ is then defined by
\begin{align*}
\chi_{M,P}(q)
&=\chi\bigl(M,\mathcal L_P^{\otimes q}\bigr).
\end{align*}
The line bundle classes $\mathcal L_F$ indexed by the nonempty flats $F$ of $M$ generate $K(M)$ \cite[Lemma~1.11]{L-L-P-P-2024}. Thus, the line bundle class associated with $P$ can be written as the Laurent monomial
$\mathcal L_P=\bigotimes_F\mathcal L_F^{\otimes\omega_{M,P}(F)}$ in these generators.
For a flat $F$ of rank one, we have $\mathcal L_F=1$ in $K(M)$, and hence rank-one flats make no contribution to $\mathcal L_P$ or its Snapper polynomial. We therefore restrict $\omega_{M,P}$ and its support to flats of rank at least two. Li~\cite[Lemma~2.8]{L-2026} showed that, for a lattice generalized permutohedron $P=\sum_{\varnothing\ne S\subseteq E}y_S\Delta_S$,
\begin{align}\label{omega}
\omega_{M,P}(F)
=\sum_{\operatorname{cl}_M(S)=F}y_S, 
\end{align}
for every flat $F$ of rank at least two.

A basic special case is the \emph{Boolean matroid} $B_n$, the matroid on $[n]$ in which every subset is independent. Hence $\operatorname{rk}_{B_n}(S)=|S|$ and $\operatorname{cl}_{B_n}(S)=S$ for $S\subseteq [n]$, which implies that every subset of $[n]$ is a flat of $B_n$. By Li~\cite[Example~2.9]{L-2026}, $\chi_{B_n,P}(q)$ is the Ehrhart polynomial of $P$.

\subsection{Dragon Hall–Rado conditions and Snapper formulas}\label{subsec:labelled-preorder}
We next consider the dragon Hall--Rado condition. A tuple $k=(k_F)_F$ of nonnegative integers indexed by the nonempty flats of $M$ is \emph{dragon Hall--Rado} if, for every
nonempty $J\subseteq\operatorname{supp}(k)$,
\begin{align*}
  \operatorname{rk}_M\left(\bigcup_{F\in J}F\right)
  \geq \sum_{F\in J}k_F+1.
\end{align*}
We write $\mathcal D(M)$ for the set of all such tuples. The condition with $J=\{F\}$ forces $k_F=0$ whenever
$\operatorname{rk}_M(F)=1$. With this notation, the Euler characteristic polynomial of the pair $(M,P)$ is given by the following formula.
\begin{thm}[{\cite[Corollary~7.5]{L-L-P-P-2024}}]
\label{thm:snapper-polymatroid-formula}
Let $M$ be a loopless matroid and $P$ a lattice generalized permutohedron on its ground set.
Then
\begin{align}\label{eq:snapper-polymatroid-formula}
\chi_{M,P}(q)=\sum_{k\in \mathcal D(M)}\prod_{\substack{F\in\mathcal{L}(M)\\
                \operatorname{rk}_M(F)\ge 2}}\binom{\omega_{M,P}(F)q+k_F-1}{k_F}
\end{align}
\end{thm}
Since the summand in \eqref{eq:snapper-polymatroid-formula} vanishes whenever
$k_F>0$ and $\omega_{M,P}(F)=0$, we restrict the sum to the set
\begin{align*}
\mathcal D(M,P)=\{k\in\mathcal D(M):\operatorname{supp}(k)\subseteq\operatorname{supp}(\omega_{M,P})\}.    
\end{align*}
Let $\mathcal F=\{F_1,\ldots,F_m\}$ be the set of flats of rank at least two satisfying
$\omega_{M,P}(F)\ne0$, and put $\omega_i=\omega_{M,P}(F_i)$ for $i\in[m]$.
Every $k\in \mathcal D(M,P)$ has support contained in $\mathcal F$, so we identify $k$ with $(k_1,\ldots,k_m)$,
where $k_i=k_{F_i}$.
Then \eqref{eq:snapper-polymatroid-formula} takes the form
\begin{align}\label{eq:snapper-support-formula}
  \chi_{M,P}(q)
  =\sum_{k\in \mathcal D(M,P)}
   \prod_{i=1}^m
   \binom{q\omega_i+k_i-1}{k_i}.
\end{align}
For $a,b\in\mathbb Z_{\ge0}^m$, we write $a\le b$ if $a_i\le b_i$ for all $i\in[m]$, and let $|a|=\sum_{i=1}^m a_i$. Recall that a finite nonempty set $D\subseteq\mathbb Z_{\ge0}^m$ is a \emph{discrete polymatroid} if it satisfies:
\begin{enumerate}
\item[(1)]\textbf{Hereditary property:} If $a\in D$ and $0\le b\le a$,
then $b\in D$;
\item[(2)] \textbf{Augmentation property:} If $a,b\in D$ with $|a|<|b|$,
then there exists $i\in[m]$ such that
$a_i<b_i$ and $a+e_i\in D$.
\end{enumerate}
A vector $b\in D$ is called a \emph{basis} of $D$ if it is maximal with respect to the componentwise
order. By the augmentation property, every basis of $D$ has the same modulus, called the \emph{rank} of $D$.
Li~\cite[Proposition~6.1]{L-2026} proved that $\mathcal D(M,P)$ is a discrete polymatroid. For $d=\deg\chi_{M,P}(q)$, the magic transform of $\chi_{M,P}(q)$ is given by
\begin{align}\label{eq:snapper-magic-transform}
C_{M,P}(z)
&=(1-z)^d\chi_{M,P}\left(\frac{z}{1-z}\right)
=\sum_{k\in\mathcal D(M,P)}(1-z)^{d-|k|}
\prod_{i=1}^m H_{k_i,\omega_i}(z),
\end{align}
where
\begin{align*}
H_{0,u}(z)=1,\qquad
H_{s,u}(z)
=\frac{1}{s!}
\prod_{j=0}^{s-1}
\bigl(j+(u-j)z\bigr)
\quad(s\geq1).
\end{align*}
Since the summand indexed by $k$ in \eqref{eq:snapper-support-formula} has degree at most $|k|\leq\operatorname{rk}(\mathcal D(M,P))$, we have $d\leq\operatorname{rk}(\mathcal D(M,P))$. Note that $C_{M,P}(z)$ is a polynomial in $z$ of degree
at most $d$.

We now allow repeated flats and retain a separate weight for each
occurrence. Let $M$ be a matroid and
$\widehat{\mathcal F}=\{\!\{\widehat F_1,\ldots,\widehat F_n\}\!\}$
a multiset of flats of $M$ of rank at least two,
with underlying set $\mathcal F=\{F_1,\ldots,F_m\}$.
For $r\in[m]$, put $\mathcal F_r=\{i\in[n]:\widehat F_i=F_r\}$.
Given $\mathbf y\in\mathbb Z_{>0}^n$, consider the lattice generalized permutohedron
\begin{align}\label{labelled poly}
P_M(\mathbf y)
=\sum_{i=1}^n y_i\Delta_{\widehat F_i}
=\sum_{r=1}^m\omega_r\Delta_{F_r},
\end{align}
where $\omega_r=\sum_{i\in\mathcal F_r}y_i$. By \eqref{omega}, we have $\omega_{M,P_M(\mathbf y)}(F_r)=\omega_r>0$
for every $r\in[m]$, so that $\operatorname{supp}(\omega_{M,P_M(\mathbf y)})=\mathcal F$. 
In this case, the summand indexed by $k$ in \eqref{eq:snapper-support-formula} has degree $|k|$ and positive
leading coefficient $\prod_{i=1}^m\omega_i^{k_i}/k_i!$. Hence $d=\operatorname{rk}(\mathcal D(M,P_M(\mathbf y)))$.

Let 
\begin{align*}
\widehat{\mathcal D}(M,P_M(\mathbf y))
=\left\{a\in\mathbb Z_{\ge0}^n:
\Big(\sum_{i\in\mathcal F_r}a_i\Big)_{r=1}^m\in\mathcal D(M,P_M(\mathbf y))\right\}.
\end{align*}
The set $\widehat{\mathcal D}(M,P_M(\mathbf y))$ is a discrete
polymatroid. Since the hereditary property is immediate from
the definition of $\widehat{\mathcal D}(M,P_M(\mathbf y))$,
it suffices to verify the augmentation property.
For $a\in\mathbb Z_{\ge0}^n$, put
\begin{align*}
\bar a=\Big(\sum_{i\in\mathcal F_j}a_i\Big)_{j=1}^m.
\end{align*}
Let $a,b\in\widehat{\mathcal D}(M,P_M(\mathbf y))$ with
$|a|<|b|$. By the augmentation property of
$\mathcal D(M,P_M(\mathbf y))$, there exists
$r\in[m]$ such that $\bar a_r<\bar b_r$ and
$\bar a+e_r\in\mathcal D(M,P_M(\mathbf y))$.
Hence $a_i<b_i$ for some $i\in\mathcal F_r$, and by
definition $a+e_i\in\widehat{\mathcal D}(M,P_M(\mathbf y))$.
The map $a\mapsto\bar a$ is a surjection from
$\widehat{\mathcal D}(M,P_M(\mathbf y))$ onto
$\mathcal D(M,P_M(\mathbf y))$ satisfying $|a|=|\bar a|$.
Thus $\mathcal D(M,P_M(\mathbf y))$ and
$\widehat{\mathcal D}(M,P_M(\mathbf y))$ have the same rank. By the definition above and the dragon Hall--Rado conditions, $a\in\widehat{\mathcal D}(M,P_M(\mathbf y))$ if and only if
\begin{align*}
\sum_{i\in J} a_i \le \operatorname{rk}_M\left(\bigcup_{i\in J}\widehat F_i \right)-1 \qquad(\varnothing\ne J\subseteq[n]).    
\end{align*}
Moreover, equation~\eqref{eq:snapper-support-formula}
can be written as
\begin{align}\label{eq:labelled-snapper-formula}
\chi_{M,P_M(\mathbf y)}(q)
=\sum_{a\in\widehat{\mathcal D}(M,P_M(\mathbf y))}
  \prod_{i=1}^n\binom{qy_i+a_i-1}{a_i},
\end{align}
since by the binomial convolution identity
\begin{align*}
\binom{q\omega_r+k_r-1}{k_r}
=\sum_{\substack{(a_i)_{i\in\mathcal F_r}\ge0\\
                  \sum_{i\in\mathcal F_r}a_i=k_r}}
  \prod_{i\in\mathcal F_r}\binom{qy_i+a_i-1}{a_i},
\qquad r\in[m].
\end{align*}
It follows from \eqref{eq:labelled-snapper-formula} that
\begin{align}\label{eq:labelled-magic-transform}
C_{M,P_M(\mathbf y)}(z)
=\sum_{a\in\widehat{\mathcal D}(M,P_M(\mathbf y))}
  (1-z)^{d-|a|}
  \prod_{i=1}^n H_{a_i,y_i}(z).
\end{align}

\subsection{Expansions of the magic transforms of Snapper polynomials}\label{subsec:snapper-completion}
We now derive expansions of the magic transforms in \eqref{eq:snapper-magic-transform} and \eqref{eq:labelled-magic-transform} via a decomposition of discrete polymatroids. For this purpose we require the following lemma.
\begin{lem}\label{lem:polymatroid-decomposition}
Let $D\subseteq\mathbb Z_{\ge0}^m$ be a discrete polymatroid, and let
\begin{align*}
\widetilde D=\{k\in D:k_i\ne1
   \text{ for every }i\in[m]\}.
\end{align*}
For every $k\in D$, set
\begin{align*}
\mathcal I_k=\{S\subseteq[m]\setminus\operatorname{supp}(k):k+\mathbf1_S\in D\},
\end{align*}
where $\mathbf1_S$ denotes the characteristic vector of $S$ for $S\subseteq[m]$.
Then $\mathcal I_k$ is the family of independent sets of a matroid $M_k$ on $[m]\setminus\operatorname{supp}(k)$,
and $D$ can be written as the disjoint union
\begin{align}\label{eq:polymatroid-decomposition}
D=\bigsqcup_{k\in\widetilde D}
\{k+\mathbf1_S:S\in\mathcal I_k\}.
\end{align}
Moreover, $\operatorname{rk}(M_k)\leq \operatorname{rk}(D)-|k|$
for every $k\in D$, with equality if
$D$ has a basis in $\{0,1\}^m$.
\end{lem}
\begin{proof}
Fix $k\in D$. We first claim that $M_k$ is a matroid. Clearly $\emptyset\in\mathcal I_k$,
and the hereditary property of $D$ implies that $\mathcal I_k$ is closed under taking subsets.
It remains to verify the augmentation property of $\mathcal I_k$. Let $S,T\in\mathcal I_k$ with $|S|<|T|$.
By the augmentation property of $D$, there exists $j\in[m]$ such that $(k+\mathbf1_S)_j<(k+\mathbf1_T)_j$ and
$k+\mathbf1_S+e_j\in D$. Hence $j\in T\setminus S$ and $S\cup\{j\}\in\mathcal I_k$, as desired.

We next claim that every $b\in D$ can be written uniquely in the form $b=k+\mathbf1_S$, where $k\in\widetilde D$
and $S\in\mathcal I_k$. The only possible choice is $S=\{i:b_i=1\}$ and $k=b-\mathbf1_S$. By the hereditary property of $D$, we have $k\in D$, and hence $k\in\widetilde D$. Since $k+\mathbf1_S=b\in D$ and
$S\cap\operatorname{supp}(k)=\emptyset$, we have $S\in\mathcal I_k$ by the definition of $\mathcal I_k$.
This proves \eqref{eq:polymatroid-decomposition}.

For every $S\in\mathcal I_k$, we have $|k|+|S|\le \operatorname{rk}(D)$, and hence $\operatorname{rk}(M_k)\le \operatorname{rk}(D)-|k|$. Now suppose that $D$ has a basis $c\in\{0,1\}^m$, and let $S$ be a basis of $M_k$. If $|k|+|S|<\operatorname{rk}(D)=|c|$, then by the augmentation property of $D$ there exists $j\in[m]$ such that $(k+\mathbf1_S)_j<c_j$ and $k+\mathbf1_S+e_j\in D$.
Since $c_j\leq1$, we have $j\notin\operatorname{supp}(k)\cup S$.
Hence $S\cup\{j\}\in\mathcal I_k$, contradicting the assumption that $S$ is a basis of $M_k$.
Thus $\operatorname{rk}(M_k)=\operatorname{rk}(D)-|k|$. This completes the proof.
\end{proof}
Note that $M_k$ need not be loopless. Lemma~\ref{lem:polymatroid-decomposition} enables us to express the magic transforms of Snapper polynomials
in terms of weighted $h$-polynomials. 
Let $M$ be an arbitrary matroid (possibly with loops) on a ground set $E$, and fix indeterminates $\mathbf u=(u_i)_{i\in E}$ indexed by $E$. The \emph{weighted $h$-polynomial} of the independence complex of $M$ is defined by
\begin{align*}
  A_M(z;\mathbf u)
  =\sum_{S\in\mathcal I(M)}
   \left(\prod_{i\in S}u_i\right)
   z^{|S|}(1-z)^{\operatorname{rk}(M)-|S|}.
\end{align*}
When $\mathbf u=\mathbf1$, it reduces to the $h$-polynomial
$h_M(z)$ of the independence complex of $M$.
As a consequence of Lemma~\ref{lem:polymatroid-decomposition}, we obtain the following Lemma.
\begin{lem}\label{thm:matroid-decomposition}
Let $D\subseteq\mathbb Z_{\ge0}^m$ be a discrete polymatroid,
and let $\mathbf u=(u_1,\ldots,u_m)$ be a family of commuting
indeterminates. With the notation of Lemma~\ref{lem:polymatroid-decomposition}, set 
$\varepsilon_k=\operatorname{rk}(D)-|k|-\operatorname{rk}(M_k)$.
Then $\varepsilon_k\geq0$ and
\begin{align}\label{eq:general-completion-formula}
\sum_{k\in D}(1-z)^{\operatorname{rk}(D)-|k|}
\prod_{i=1}^m H_{k_i,u_i}(z)
&=\sum_{k\in\widetilde D}
(1-z)^{\varepsilon_k}
\left(\prod_{i\in\operatorname{supp}(k)}
H_{k_i,u_i}(z)\right)
A_{M_k}(z;\mathbf u),
\end{align}
where the weights in $A_{M_k}$ are restricted to the ground
set of $M_k$. If $D$ has a basis in $\{0,1\}^m$, then
$\varepsilon_k=0$ for every $k\in\widetilde D$.
\end{lem}
\begin{proof}
The assertions concerning $\varepsilon_k$ follow immediately
from Lemma~\ref{lem:polymatroid-decomposition}.
By \eqref{eq:polymatroid-decomposition} and the identities
$H_{0,u}(z)=1$ and $H_{1,u}(z)=uz$, the left-hand side of
\eqref{eq:general-completion-formula} is equal to 
\begin{align*}
&\sum_{k\in\widetilde D}
\left(\prod_{i\in\operatorname{supp}(k)}
H_{k_i,u_i}(z)\right)
\sum_{S\in\mathcal I_k}
\left(\prod_{j\in S}u_j\right)
z^{|S|}(1-z)^{\operatorname{rk}(D)-|k|-|S|}\\
=&\sum_{k\in\widetilde D}
(1-z)^{\varepsilon_k}
\left(\prod_{i\in\operatorname{supp}(k)}
H_{k_i,u_i}(z)\right)
A_{M_k}(z;\mathbf u),
\end{align*}
where the last equality follows from the definition of $A_{M_k}(z;\mathbf u)$.
\end{proof}
With the notation of Lemma~\ref{lem:polymatroid-decomposition} and Lemma~\ref{thm:matroid-decomposition},
we obtain the following expansions.
\begin{thm}\label{cor:snapper-decomposition}
Let $M$ be a loopless matroid. The following result holds.
\begin{enumerate}
\item[(1)] Let $P$ be a lattice generalized permutohedron on the ground set of $M$, and put $D=\mathcal D(M,P)$. Write $\operatorname{supp}(\omega_{M,P})=\{F_1,\ldots,F_m\}$ and set $\boldsymbol\omega=(\omega_1,\ldots,\omega_m)$,
where $\omega_i=\omega_{M,P}(F_i)$. If $\deg\chi_{M,P}=\operatorname{rk}(\mathcal D(M,P))$,
then we have 
\begin{align*}
C_{M,P}(z)
=\sum_{k\in\widetilde D}
(1-z)^{\varepsilon_k}
\left(\prod_{i\in\operatorname{supp}(k)}
H_{k_i,\omega_i}(z)\right)
A_{M_k}(z;\boldsymbol\omega).
\end{align*}
\item[(2)] Let $P_M(\mathbf y)$ be the lattice generalized permutohedron
in \eqref{labelled poly} with $\mathbf y\in\mathbb Z_{>0}^n$, and put $D=\widehat{\mathcal D}(M,P_M(\mathbf y))$.  Then we have
\begin{align}\label{eq:labelled-completion-formula}
C_{M,P_M(\mathbf y)}(z)
=\sum_{a\in\widetilde D}
(1-z)^{\varepsilon_a}
\left(\prod_{i\in\operatorname{supp}(a)}
H_{a_i,y_i}(z)\right)
A_{M_a}(z;\mathbf y).
\end{align}
\end{enumerate}
\end{thm}
\begin{proof}
We showed in Subsection~\ref{subsec:labelled-preorder} that when $\mathbf y\in\mathbb Z_{>0}^n$,
\begin{align*}
\deg\chi_{M,P_M(\mathbf y)}
=\operatorname{rk}(\mathcal D(M,P_M(\mathbf y)))
=\operatorname{rk}(\widehat{\mathcal D}(M,P_M(\mathbf y))).
\end{align*}
Statements {\rm(1)} and {\rm(2)} therefore follow from
Lemma~\ref{thm:matroid-decomposition} together with
\eqref{eq:snapper-magic-transform} and
\eqref{eq:labelled-magic-transform}, respectively.
\end{proof}
We conclude this subsection by showing that $A_M(z;\mathbf1+\mathbf u)$ has nonnegative coefficients
through an expansion in terms of the $h$-polynomials of contractions of $M$. Recall that for $J\subseteq E$, the contraction $M/J$ is a matroid on $E\setminus J$ with rank function
\begin{align*}
\operatorname{rk}_{M/J}(S)
=\operatorname{rk}_M(S\cup J)
-\operatorname{rk}_M(J),
\qquad S\subseteq E\setminus J.
\end{align*}
In particular, if $J\in\mathcal I(M)$, then $\operatorname{rk}(M/J)=\operatorname{rk}(M)-|J|$,
and
\begin{align*}
\mathcal I(M/J)
=\{S\subseteq E\setminus J:
S\cup J\in\mathcal I(M)\}.
\end{align*}
Note that when $u_i=1$ for every $i\in E$, the polynomial $A_M(z;\mathbf u)$ reduces to the $h$-polynomial
$h_M(z)$ of the independence complex of $M$. Since the independence complex of every matroid (possibly with loops)
is shellable (see Bj\"orner~\cite{B-1992}), $h_M(z),h_{M/J}(z)\in\mathbb{Z}_{\ge 0}[z]$.
\begin{lem}\label{lem:weighted-independence}
Let $M$ be a matroid on a ground set $E$.
Given variables $\mathbf u=(u_i)_{i\in E}$,
write $\mathbf v=(1+u_i)_{i\in E}$. Then
\begin{align}\label{eq:weighted-independence}
  A_M(z;\mathbf v)
  =\sum_{J\in\mathcal I(M)}
   \left(\prod_{j\in J}u_j\right)
   z^{|J|}h_{M/J}(z).
\end{align}
In particular, $A_M(z;\mathbf v)\in\mathbb Z_{\geq 0}[z,\mathbf u]$.
\end{lem}

\begin{proof}
By the definition of $A_M(z;\mathbf v)$, we have
\begin{align*}
  A_M(z;\mathbf v)
  &=\sum_{S\in\mathcal I(M)}\sum_{J\subseteq S}
    \left(\prod_{j\in J}u_j\right)
    z^{|S|}(1-z)^{\operatorname{rk}(M)-|S|}\\
  &=\sum_{J\in\mathcal I(M)}
    \left(\prod_{j\in J}u_j\right)z^{|J|}
    \sum_{T\in\mathcal I(M/J)}
    z^{|T|}(1-z)^{\operatorname{rk}(M/J)-|T|}\\
  &=\sum_{J\in\mathcal I(M)}
    \left(\prod_{j\in J}u_j\right)z^{|J|}h_{M/J}(z),
\end{align*}
as desired. The last assertion follows immediately from
$h_{M/J}(z)\in\mathbb Z_{\geq 0}[z]$.
\end{proof}
\subsection{Application}
\label{subsec:parking-application}
We retain the notation of the preceding subsection and derive sufficient conditions for the magic positivity of
Snapper polynomials from the results established above.
\begin{cor}\label{cor:snapper-positivity}
Let $M$ be a matroid and $\widehat{\mathcal F}=\{\!\{\widehat F_1,\ldots,\widehat F_n\}\!\}$
a multiset of flats of $M$ of rank at least two.
Suppose that $\widehat{\mathcal D}(M,P_M(\mathbf y))$
has a basis in $\{0,1\}^n$. Then $\chi_{M,P_M(\mathbf y)}(t)$
is magic positive whenever $\mathbf y\in\mathbb Z_{>0}^n$ and $y_i\ge\operatorname{rk}_M(\widehat F_i)-2$
for every $i\in[n]$.
\end{cor}
\begin{proof}
Set $D=\widehat{\mathcal D}(M,P_M(\mathbf y))$.
By hypothesis and Lemma~\ref{lem:polymatroid-decomposition},
we have $\varepsilon_a=0$ for every $a\in\widetilde D$.
By the definition of $D$, we have
$a_i\le\operatorname{rk}_M(\widehat F_i)-1$.
Hence $y_i\ge\operatorname{rk}_M(\widehat F_i)-2\ge a_i-1$. Thus, $H_{a_i,y_i}(z)$ has nonnegative coefficients
for every $i\in\operatorname{supp}(a)$.
The result now follows from Lemma~\ref{lem:weighted-independence}
and Theorem~\ref{cor:snapper-decomposition}.
\end{proof}
\begin{cor}\label{cor:ehrhart-positivity}
Let $G$ be a bipartite graph with bipartition
$\mathcal L=\{\ell_1,\ldots,\ell_m\}$ and
$\mathcal R=\{r_1,\ldots,r_n\}$.
Set $I_i=\{j:\{\ell_i,r_j\}\in E(G)\}$, and assume that $|I_i|\ge2$ for every $i\in[m]$.
Suppose that there exists a subset $S\subseteq\mathcal L$ with $|S|=n-1$
such that $G-r$ has a matching covering $S$ for every $r\in\mathcal R$.
Then $P_G(\mathbf y)=\sum_{i=1}^m y_i\Delta_{I_i}$
has a magic-positive Ehrhart polynomial whenever
$\mathbf y\in\mathbb Z_{>0}^m$ and
$y_i\ge |I_i|-2$ for all $i\in[m]$.
\end{cor}
\begin{proof}
Let $M$ be the Boolean matroid on $[n]$ and
$\widehat{\mathcal F}=\{\!\{I_1,\ldots,I_m\}\!\}$.
Then $P_M(\mathbf y)=P_G(\mathbf y)$ and
$\operatorname{rk}_M(I_i)=|I_i|$ for every $i\in[m]$. By Corollary~\ref{cor:snapper-positivity}, it suffices to show that $\widehat{\mathcal D}(M,P_M(\mathbf y))$ has a basis in $\{0,1\}^m$.
Let $S'=\{i\in[m]:\ell_i\in S\}$.
For every nonempty $J\subseteq S'$, we may choose
$j\in\bigcup_{i\in J}I_i$.
Since $G-r_j$ has a matching covering $S$, we have
\begin{align*}
  \operatorname{rk}_M\left(\bigcup_{i\in J}I_i\right)
  =\left|\bigcup_{i\in J}I_i\right|\ge |J|+1.
\end{align*}
By the dragon Hall--Rado condition, we have $\mathbf 1_{S'}\in\widehat{\mathcal D}(M,P_M(\mathbf y))$ and 
$\operatorname{rk}(\widehat{\mathcal D}(M,P_M(\mathbf y)))\le n-1$.
Since $|S'|=n-1$, the vector $\mathbf 1_{S'}$ is a basis, as desired.
\end{proof}
\begin{rem}\label{Li_Minkowski sum}
Li~\cite[Corollary~6.11]{L-2026} proved that if
$y_I\ge |I|-1$ for every $I$ with $y_I>0$, then
the $\mathbf y$-generalized permutohedron
$P=\sum_I y_I\Delta_I$ is magic positive.
Let us note, however, that not all cases of
Corollary~\ref{cor:ehrhart-positivity} are covered by Li's result.
\end{rem}
A concrete example is the magic positivity of generalized parking function polytopes. 
Let $\alpha=(\alpha_1,\ldots,\alpha_n)\in\mathbb Z_{>0}^n$.
A vector $\beta=(\beta_1,\ldots,\beta_n)\in\mathbb Z_{>0}^n$
is called an \emph{$\alpha$-parking function} if its nondecreasing rearrangement $\beta'_1\le\cdots\le\beta'_n$ satisfies $\beta'_i\le\alpha_1+\cdots+\alpha_i$ for every $i\in[n]$. The convex hull of all $\alpha$-parking functions is called the \emph{$\alpha$-parking-function polytope}, denoted by $\mathfrak X_n(\alpha)$.
For positive integers $p$ and $q$, we write
$\mathfrak X_n(p,q)=\mathfrak X_n(p,q,\ldots,q)$.
In particular, $\mathfrak X_n(1,1)$ is the classical
parking-function polytope studied in~\cite{A-W-2022,S-2022}.
For further information on generalized parking-function polytopes,
see~\cite{H-L-V-2024,B-C-D-L-M-N-V-2026}.
For the two-parameter parking-function polytopes,
Hill, Luo, Trinh and Vindas-Mel\'endez~\cite[Corollary~6.1]{H-L-T-V-2026}
showed that $\mathfrak X_n(p,q)$ is integrally equivalent to
\begin{align}
  P_n(p,q)
  &:=(p-1)\sum_{i=1}^n\Delta_{\{i,n+1\}}
  +q\sum_{1\le i<j\le n}\Delta_{\{i,j,n+1\}}.
  \label{eq:parking-simplex-model}
\end{align}
As an application of Corollary~\ref{cor:ehrhart-positivity}, we give another proof of their characterization of magic positivity.
\begin{prop}[{\cite[Theorem~7.2]{H-L-T-V-2026}}]
\label{prop:parking-application}
For $n,p,q\in\mathbb Z_{>0}$, the Ehrhart polynomial of
$\mathfrak X_n(p,q)$ is magic positive if and only if
$(n,p,q)\ne(2,1,1)$.
\end{prop}
\begin{proof}
We first consider the case $n\le 2$ and $p = 1$. If $n=p=1$, the magic transform of $\mathfrak X_1(1,q)=\{1\}$ is $1$ and hence is magic positive. If $n=2$ and $p=1$, since the Ehrhart
polynomial of $P_2(1,q)=q\Delta_{\{1,2,3\}}$ is $\binom{qt+2}{2}$, its magic transform is
\begin{align*}
(1-z)^2\binom{qz/(1-z)+2}{2}=1+\frac{3q-4}{2}z+\frac{(q-1)(q-2)}{2}z^2.   
\end{align*}
For positive integers $q$, this polynomial has
nonnegative coefficients if and only if $q\ge2$. Thus $(n,p,q)= (2,1,1)$ is the unique exception among these cases. 

For the remaining cases ($p \ge 2$ or $p=1$, $n \ge 3$), let $G$ be the bipartite graph with right and left vertex sets 
\begin{align*}
\mathcal R=\{r_1,r_2,\ldots,r_{n+1}\}, \qquad \mathcal L = \{\ell_I: I \in \{\{i,n+1\}, \{i,j,n+1\}\}\},    
\end{align*}
respectively. Every left vertex is adjacent to $r_{n+1}$. If $p\ge2$, then $r_i$ is adjacent to
$\ell_{\{i,n+1\}}$ for every $i\in[n]$; if $p=1$ and $n\ge3$, then each $r_i$ belongs to a three-element support. Hence $G$ is connected. Its left neighborhoods are pairwise distinct and have cardinality $2$ or $3$. Moreover, $y_I = p - 1 \ge 0$ for any $I = \{i,n+1\}$; $y_I = q \ge 1$ for any $I = \{i,j,n+1\}$. It remains to find the matching. 

For the case $p\ge2$, let $S=\big\{\ell_{\{i,n+1\}}:i=1,2,\dots,n\big\}$. Then $|S|=n=|\mathcal R|-1$. In $G - r_{n+1}$, we match $\ell_{\{i,n+1\}}$ to $r_i$ for every $i\in[n]$. In $G - r_j$ ($j\in[n]$), match $\ell_{\{j,n+1\}}$ to $r_{n+1}$ and $\ell_{\{i,n+1\}}$ to $r_i$ for every $i\ne j$. In each construction, we have a matching covering $S$.

Now suppose that $p=1$ and $n\ge3$. Let $S=\big\{\ell_{\{i,i+1,n+1\}}:i=1,2,\dots,n-1\big\} \cup \big\{ \ell_{\{1,n,n+1\}} \big\}$. We also have $|S|=n=|\mathcal R|-1$ since $n\ge 3$. The matching covering $S$ can be constructed as follows: In $G - r_{n+1}$, we match $\ell_{\{1,n,n+1\}}$ to $r_n$ and $\ell_{\{i,i+1,n+1\}}$ to $r_i$ for every $1 \le i \le n-1$. In $G - r_j$, match $\ell_{\{j,j+1,n+1\}}$ to $r_{n+1}$ and $\ell_{\{i,i+1,n+1\}}$ to $r_i$ for every $i\ne j$. 

By Corollary~\ref{cor:ehrhart-positivity}, magic positivity holds for these remaining cases. This completes the proof.
\end{proof}

In particular, the classical parking-function polytope
$\mathfrak X_n(1,1)$ is magic positive for $n\ge3$.
The case $q=1$ also recovers the result of Liu and
Zhang~\cite[Theorem~1.3]{L-Z-2026} on the magic positivity
of partial permutohedra, by the integral affine
equivalence in \cite[Proposition~3.16]{H-L-V-2024}.
\section{A sufficient condition from preorder structure}\label{sec 3}

In this section, we study the magic positivity of Snapper polynomials associated with a class of lattice generalized permutohedra with the aid of the theory of transversal matroids and a formula of Oh~\cite{O-2013}.

We first describe this class in terms of multisets of flats. Let $M$ be a matroid and
$\widehat{\mathcal F}=\{\!\{\widehat F_1,\ldots,\widehat F_n\}\!\}$
a multiset of flats of $M$ of rank at least two,
with underlying set $\mathcal F=\{F_1,\ldots,F_m\}$.
For $i\in[n]$, let $\Lambda_i=\{j\in[n]:\widehat F_j\subseteq\widehat F_i\}$,
and put $\Lambda(J)=\bigcup_{i\in J}\Lambda_i$ for $J\subseteq[n]$. 
A preorder on a set is a reflexive and transitive relation
on that set. Define $i\leq_\tau j$ in $[n]$ if
$\widehat F_i\supseteq\widehat F_j$.
Then $\tau=([n],\leq_\tau)$ is a preorder, and $\Lambda_i$
is the principal order filter generated by $i$.
We say that $\widehat{\mathcal F}$ is of \emph{generalized preorder type} if there exists a subset $K\subseteq[n]$
such that
\begin{align}\label{eq:preorder-flat-condition}
\operatorname{rk}_M
\left(\bigcup_{i\in J}\widehat F_i\right)-1
\ge|\Lambda(J)\cap K|
\qquad(\varnothing\ne J\subseteq[n]),
\end{align}
with equality whenever $|J|=1$.
Given $\mathbf y\in\mathbb Z_{>0}^n$, consider the lattice generalized permutohedron $P_M(\mathbf y)$ defined in \eqref{labelled poly}. For convenience, we abbreviate $\widehat{\mathcal D}(M,P_M(\mathbf y))$ to $D$. The following lemma gives a characterization of $D$.
\begin{lem}\label{lem:preorder-D}
Suppose that $\widehat{\mathcal F}$ is of generalized
preorder type, with $K$ as in \eqref{eq:preorder-flat-condition}. For $a\in\mathbb Z_{\ge0}^n$, we have
\begin{align}\label{eq:preorder-D}
a\in D
\quad\Longleftrightarrow\quad
\sum_{i\in J}a_i\le|\Lambda(J)\cap K|
\qquad(\varnothing\ne J\subseteq[n]).
\end{align}
Moreover, $\operatorname{rk}(D)=|K|$ and $\mathbf1_K$
is a basis of $D$.
\end{lem}
\begin{proof}
The ``if'' part of \eqref{eq:preorder-D} is immediate from \eqref{eq:preorder-flat-condition}
and the dragon Hall--Rado conditions.
In particular, since $J\subseteq\Lambda(J)$, we have $\mathbf1_K\in D$.
To prove the converse, let $a\in D$ and $\varnothing\ne J\subseteq[n]$.
Set $b_i=a_i$ if $i\in J$ and $b_i=0$ otherwise.
By the hereditary property of $D$, both $b$ and
$\mathbf1_{\Lambda(J)\cap K}$ belong to $D$. Suppose that $|b|>|\Lambda(J)\cap K|$. By the augmentation property of $D$, there exists
$i\in\operatorname{supp}(b)\subseteq J$ such that $c=\mathbf1_{\Lambda(J)\cap K}+e_i\in D$.
Since $i\in\Lambda_i\subseteq\Lambda(J)$, we have
\begin{align*}
\sum_{j\in\Lambda_i}c_j
=|\Lambda_i\cap K|+1
=\operatorname{rk}_M(\widehat F_i)=\operatorname{rk}_M\left(\bigcup_{j\in\Lambda_i}\widehat F_j\right),
\end{align*}
contrary to the dragon Hall--Rado condition.
Equation~\eqref{eq:preorder-D} in the case $J=[n]$
gives $|a|\le|K|$ for every $a\in D$.
Since $\mathbf1_K\in D$, the last assertion is immediate.
\end{proof}
For fixed $a\in D$, recall that $M_a$ is a matroid (possibly with loops) on
$[n]\setminus\operatorname{supp}(a)$.
Let $M_{a,K}=M_a|({K\setminus\operatorname{supp}(a)})$ be the restriction of $M_a$ to
$K\setminus\operatorname{supp}(a)$ (see \cite[Section~1.3]{O-2011}). Thus
\begin{align*}
\mathcal I(M_{a,K})=
\{S\subseteq K\setminus\operatorname{supp}(a):
a+\mathbf1_S\in D\}.
\end{align*}
As in the proof of Lemma~\ref{lem:polymatroid-decomposition}, we have the disjoint union
\begin{align}\label{eq:restricted-polymatroid-decomposition}
D=\bigsqcup_{a\in\widetilde D_K}
\{a+\mathbf1_S:S\in\mathcal I(M_{a,K})\}, 
\end{align}
where 
\begin{align*}
\widetilde D_K=\{a\in D:a_i\ne1\text{ for every }i\in K\}.
\end{align*}
Indeed, for every $b\in D$, the only possible choice is
$S=\{i\in K:b_i=1\}$ and $a=b-\mathbf1_S$. Since $\mathbf1_K$ is a basis of $D$
by Lemma~\ref{lem:preorder-D}, the augmentation argument
in the proof of Lemma~\ref{lem:polymatroid-decomposition}
also gives $\operatorname{rk}(M_{a,K})=|K|-|a|$
for every $a\in D$.
We therefore obtain from
\eqref{eq:restricted-polymatroid-decomposition}
the following analogue of \eqref{eq:labelled-completion-formula}:
\begin{align}\label{eq:restricted-snapper-completion-formula}
C_{M,P_M(\mathbf y)}(z)
=\sum_{a\in\widetilde D_K}
\left(\prod_{i\in\operatorname{supp}(a)}H_{a_i,y_i}(z)\right)
A_{M_{a,K}}(z;\mathbf y). 
\end{align}
Throughout this section, we retain the notation of Section~\ref{sec:matroid-preliminaries} and assume that $\widehat{\mathcal F}$ is of generalized preorder type.
\subsection{Transversal matroids}
In view of \eqref{eq:weighted-independence} and \eqref{eq:restricted-snapper-completion-formula}, it is natural to
consider the $h$-polynomials $h_{M_{a,K}/J}(z)$ for
$a\in\widetilde D_K$ and $J\in\mathcal I(M_{a,K})$.
We first show that $M_{a,K}$ is cotransversal. For this purpose, we recall some terminology.
Let $\mathcal A=(A_1,\ldots,A_r)$ be a family of subsets
of a finite set $V$, with repetitions allowed.
A \emph{transversal} of $\mathcal A$ is an $r$-element
set $\{x_1,\ldots,x_r\}$ whose elements can be indexed
such that $x_i\in A_i$ for every $i\in[r]$.
A \emph{partial transversal} is a transversal of a
subfamily of $\mathcal A$.
The partial transversals of $\mathcal A$ form the
independent sets of a matroid on $V$, called the
\emph{transversal matroid} with \emph{presentation}
$\mathcal A$.
A matroid is \emph{cotransversal} if its dual is transversal. A useful criterion for the existence of a transversal
is the following result of Hall \cite{H-1935}.
\begin{lem}[{\cite{H-1935}}]\label{lem:hall}
Let $\mathcal A=(A_1,\ldots,A_r)$ be an indexed family
of subsets of a finite set $V$, with repetitions allowed.
Then $\mathcal A$ admits a transversal if and only if
\begin{align*}
\left|
\bigcup_{i\in I}A_i
\right|
\geq |I|
\qquad
\text{for every nonempty }I\subseteq[r].
\end{align*}
\end{lem}
\begin{lem}\label{lem:preorder-completion-duality}
For every $a\in D$, the matroid
$M_{a,K}$ is cotransversal.
\end{lem}
\begin{proof}
Fix $a\in D$, and let $\mathcal A_a$ be the
indexed family consisting of $a_i-(\mathbf1_K)_i$ copies of
$(\Lambda_i\cap K)\setminus\operatorname{supp}(a)$ for each
$i\in\operatorname{supp}(a)$.
Let $T_a$ be the transversal matroid on
$K\setminus\operatorname{supp}(a)$ with presentation
$\mathcal A_a$. We claim that $M_{a,K}=T_a^*$.
For $S\subseteq K\setminus\operatorname{supp}(a)$,
we first establish the equivalence
\begin{equation}\label{eq:preorder-transversal-criterion}
a+\mathbf1_S\in D
\quad\Longleftrightarrow\quad
K\setminus(\operatorname{supp}(a)\cup S)
\text{ contains a transversal of }\mathcal A_a.
\end{equation}
By \eqref{eq:preorder-D}, the left-hand condition in~\eqref{eq:preorder-transversal-criterion} is equivalent to
\begin{equation}\label{eq:completion-feasibility}
\sum_{i\in J}a_i+|J\cap S|\le|\Lambda(J)\cap K|
\quad\text{for every nonempty }J\subseteq[n].
\end{equation}
By Lemma~\ref{lem:hall} applied to $(A\setminus S)_{A\in\mathcal A_a}$,
the right-hand condition in~\eqref{eq:preorder-transversal-criterion} is equivalent to
\begin{equation}\label{eq:completion-hall}
\sum_{i\in J\cap\operatorname{supp}(a)}(a_i-(\mathbf1_K)_i)
\le|(\Lambda(J)\cap K)\setminus(\operatorname{supp}(a)\cup S)|
\quad\text{for every nonempty }J\subseteq[n].
\end{equation}
From the definition of $\Lambda$, it is clear that
$J\subseteq\Lambda(J)$ and $\Lambda(\Lambda(J))=\Lambda(J)$.
If we replace $J$ by $\Lambda(J)$ in
\eqref{eq:completion-feasibility} and \eqref{eq:completion-hall},
the left-hand sides can only increase and the right-hand sides
remain unchanged. Hence it suffices to consider nonempty
$J\subseteq[n]$ with $\Lambda(J)=J$. For such $J$, we have
\begin{align*}
\sum_{i\in J}a_i+|J\cap S|\le|J\cap K|
\quad\Longleftrightarrow\quad
\sum_{i\in J\cap\operatorname{supp}(a)}(a_i-(\mathbf1_K)_i)
\le|(J\cap K)\setminus(\operatorname{supp}(a)\cup S)|,
\end{align*}
thereby proving \eqref{eq:preorder-transversal-criterion}.
Equation~\eqref{eq:preorder-transversal-criterion} with
$S=\varnothing$ shows that $\mathcal A_a$ admits a transversal.
Thus $\operatorname{rk}(T_a)=|a|-|K\cap\operatorname{supp}(a)|$,
and the transversals of $\mathcal A_a$ are precisely the bases of $T_a$.
Moreover, from \eqref{eq:preorder-transversal-criterion} and
\cite[Proposition~2.1.6(ii)]{O-2011}, we have
\begin{align*}
S\in\mathcal I(M_{a,K})
\Longleftrightarrow
K\setminus(\operatorname{supp}(a)\cup S)
\text{ contains a basis of }T_a
\Longleftrightarrow S\in\mathcal I(T_a^*).
\end{align*}
Hence $M_{a,K}=T_a^*$.
\end{proof}
There is a formula of Oh~\cite{O-2013} for the $h$-polynomials of cotransversal matroids.
\begin{prop}[{\cite[Proposition~32]{O-2013}}]
\label{prop:oh-preorder}
Let $T$ be a rank-$r$ transversal matroid on $V$
with presentation $(A_1,\ldots,A_r)$. Then
\begin{align*}
h_{T^*}(z)=
\sum_{\substack{
v\in\mathbb Z_{>0}^r\\
\sum_{i\in I}v_i
\leq
\left|\bigcup_{i\in I}A_i\right|
\text{ for every }\varnothing\ne I\subseteq[r]
}}
z^{|v|-r}.
\end{align*}
\end{prop}
We now use Proposition~\ref{prop:oh-preorder} to compute the $h$-polynomials $h_{M_{a,K}/J}(z)$ for $a\in\widetilde D_K$.
\begin{lem}\label{lem:preorder-marked}
Let $a\in\widetilde D_K$ and $J\in\mathcal I(M_{a,K})$. Then
\begin{align}
  h_{M_{a,K}/J}(z) =
  \sum_{\substack{
    c\ge a,\ \operatorname{supp}(c)=\operatorname{supp}(a)\\
    c+\mathbf1_J\in D
  }}
  z^{|c|-|a|}
  \prod_{i\in\operatorname{supp}(a)}
  \binom{c_i-(\mathbf1_K)_i-1}{a_i-(\mathbf1_K)_i-1}.
  \label{eq:preorder-marked}
\end{align}
\end{lem}
\begin{proof}
The assertion is clear for $a=0$, so assume that $a\ne0$.
By Lemma~\ref{lem:preorder-completion-duality},
$M_{a,K}=T_a^*$ and hence $(M_{a,K}/J)^*=T_a\setminus J$.
Since $J\in\mathcal I(T_a^*)$, it follows from
\cite[Proposition~2.1.6(ii) and (3.2.8)]{O-2011}
that $T_a\setminus J$ has rank $|a|-|K\cap\operatorname{supp}(a)|$
and has a presentation consisting of $a_i-(\mathbf1_K)_i$ copies of
$(\Lambda_i\cap K)\setminus(\operatorname{supp}(a)\cup J)$
for every $i\in\operatorname{supp}(a)$.

For each $i\in\operatorname{supp}(a)$, let $v_{i,p}$ be
the positive integer assigned to the $p$-th copy, where
$1\le p\le a_i-(\mathbf1_K)_i$. Write $v=(v_{i,p})$.
By Proposition~\ref{prop:oh-preorder}, we have
\begin{align*}
  h_{M_{a,K}/J}(z)=
  \sum_{\substack{
    v\in\mathbb Z_{>0}^{|a|-|K\cap\operatorname{supp}(a)|}\\
    \sum_{i\in I}\sum_{p=1}^{a_i-(\mathbf1_K)_i}v_{i,p}
    \le |(\Lambda(I)\cap K)\setminus(\operatorname{supp}(a)\cup J)|\\
    \text{for every }\varnothing\ne I\subseteq\operatorname{supp}(a)
  }}
  z^{|v|-|a|+|K\cap\operatorname{supp}(a)|}.
\end{align*}
Set $c_i=(\mathbf1_K)_i+\sum_{p=1}^{a_i-(\mathbf1_K)_i}v_{i,p}$ for
$i\in\operatorname{supp}(a)$ and $c_i=0$ otherwise.
Then $c\ge a$, $\operatorname{supp}(c)=\operatorname{supp}(a)$, and
$|v|-|a|+|K\cap\operatorname{supp}(a)|=|c|-|a|$. The summation conditions become
\begin{align*}
  \sum_{i\in I}(c_i-(\mathbf1_K)_i)
  \le
  |(\Lambda(I)\cap K)\setminus(\operatorname{supp}(a)\cup J)|\qquad
(\varnothing\ne I\subseteq\operatorname{supp}(a)).
\end{align*}
As in the proof of Lemma~\ref{lem:preorder-completion-duality},
this is equivalent to $c+\mathbf1_J\in D$. For a fixed $c$ and each $i\in\operatorname{supp}(a)$,
there are $\binom{c_i-(\mathbf1_K)_i-1}{a_i-(\mathbf1_K)_i-1}$ ways to choose the positive integers
$v_{i,1},\ldots,v_{i,a_i-(\mathbf1_K)_i}$ with sum $c_i-(\mathbf1_K)_i$. We now sum the contributions over all admissible $c$, which proves~\eqref{eq:preorder-marked}.
\end{proof}

\subsection{Generalized preorder type and magic positivity}
The results of the preceding subsection enable us to
simplify the expression for the magic transform of
$\chi_{M,P_M(\mathbf y)}(q)$.
\begin{thm}\label{thm:preorder-snapper}
Suppose that $\widehat{\mathcal F}$ is of generalized preorder type.
Then, for every $\mathbf y\in\mathbb Z_{>0}^n$,
\begin{align}
  C_{M,P_M(\mathbf y)}(z)=
  \sum_{b\in D}
  \prod_{\substack{i\in K\\b_i=1}}\bigl((y_i-1)z\bigr)
  \prod_{b_i>(\mathbf1_K)_i}
  \left(
    \sum_{r=1+(\mathbf1_K)_i}^{b_i}
    \binom{b_i-(\mathbf1_K)_i-1}{r-(\mathbf1_K)_i-1}
    z^{b_i-r}H_{r,y_i}(z)
  \right).
  \label{eq:preorder-product-expansion}
\end{align}
\end{thm}
\begin{proof}
For every $a\in\widetilde D_K$,
\eqref{eq:weighted-independence} and
Lemma~\ref{lem:preorder-marked} together yield
\begin{align}
  A_{M_{a,K}}(z;\mathbf y)
  &=
  \sum_{J\in\mathcal I(M_{a,K})}
  \left(\prod_{j\in J}(y_j-1)\right)z^{|J|}
  \sum_{\substack{
    c\ge a,\ \operatorname{supp}(c)=\operatorname{supp}(a)\\
    c+\mathbf1_J\in D
  }}
  z^{|c|-|a|}
  \prod_{i\in\operatorname{supp}(a)}
  \binom{c_i-(\mathbf1_K)_i-1}{a_i-(\mathbf1_K)_i-1}.
  \label{eq:preorder-nonzero-contribution}
\end{align}
We substitute \eqref{eq:preorder-nonzero-contribution}
into \eqref{eq:restricted-snapper-completion-formula} and collect
the terms with the same $b=c+\mathbf1_J$.
Fix $b\in D$. Since $c\in\widetilde D_K$ and
$J\subseteq K\setminus\operatorname{supp}(c)$, both
$J=\{i\in K:b_i=1\}$ and $c=b-\mathbf1_J$
are uniquely determined. The conditions $a\in\widetilde D_K$, $c\ge a$, and
$\operatorname{supp}(c)=\operatorname{supp}(a)$ imply that
$a_i=0$ if $b_i\le(\mathbf1_K)_i$ and
$1+(\mathbf1_K)_i\le a_i\le b_i$ otherwise.
Conversely, every such $a$ belongs to $\widetilde D_K$
and satisfies $J\in\mathcal I(M_{a,K})$, since
$a+\mathbf1_J\le b$ and $D$ satisfies the hereditary property. Hence
\begin{small}
\begin{align*}
  C_{M,P_M(\mathbf y)}(z)
  &=
  \sum_{b\in D}
  \prod_{\substack{i\in K\\b_i=1}}\bigl((y_i-1)z\bigr)
  \sum_{\substack{
    a\in\mathbb Z_{\ge0}^n\\
    a_i=0\ \text{if }b_i\le(\mathbf1_K)_i\\
    1+(\mathbf1_K)_i\le a_i\le b_i\
    \text{if }b_i>(\mathbf1_K)_i
  }}
  \left(\prod_{b_i>(\mathbf1_K)_i}
  \binom{b_i-(\mathbf1_K)_i-1}{a_i-(\mathbf1_K)_i-1}
  z^{b_i-a_i}H_{a_i,y_i}(z)\right)\\
  &=
  \sum_{b\in D}
  \prod_{\substack{i\in K\\b_i=1}}\bigl((y_i-1)z\bigr)
  \prod_{b_i>(\mathbf1_K)_i}
  \left(
    \sum_{r=1+(\mathbf1_K)_i}^{b_i}
    \binom{b_i-(\mathbf1_K)_i-1}{r-(\mathbf1_K)_i-1}
    z^{b_i-r}H_{r,y_i}(z)
  \right),
\end{align*}
\end{small}
as desired.
\end{proof}
To further analyze \eqref{eq:preorder-product-expansion}, set $B_{0,w}(z)=1$, $B_{1,w}(z)=(w-1)z$,
and $Q_{0,w}(z)=1$, and define
\begin{equation}\label{eq:preorder-local-factors}
\begin{aligned}
  B_{s,w}(z)
  &=
  \sum_{r=2}^s
  \binom{s-2}{r-2}z^{s-r}H_{r,w}(z)
  \qquad(s\ge2),\\
  Q_{s,w}(z)
  &=
  \sum_{r=1}^s
  \binom{s-1}{r-1}z^{s-r}H_{r,w}(z)
  \qquad(s\ge1).
\end{aligned}
\end{equation}

We next consider the nonnegativity of the coefficients of these polynomials.
\begin{lem}\label{lem:preorder-local-positive}
For every $s\ge0$, we have
$B_{s,1+w}(z),Q_{s,1+w}(z)\in\mathbb Q_{\ge0}[z,w]$.
\end{lem}
\begin{proof}
By the definitions of $B_{s,w}(z)$ and $Q_{s,w}(z)$, we obtain 
\begin{align*}
  \sum_{j=0}^{s}z^{s-j}B_{j,w}(z)
  &=wz^s+\sum_{r=2}^{s}z^{s-r}H_{r,w}(z)
  \sum_{j=r}^{s}\binom{j-2}{r-2}\\
  &=\sum_{r=1}^{s}\binom{s-1}{r-1}
  z^{s-r}H_{r,w}(z)=Q_{s,w}(z).
\end{align*}
for every $s\ge1$. Hence, it suffices to show that $B_{s,1+w}(z)\in\mathbb Q_{\ge0}[z,w]$ for every $s\ge0$.
By the generalized binomial theorem~\cite[Eq.~(1.5)]{S-2012}, we have
\begin{align*}
\sum_{r\ge0}H_{r,1+w}(z)t^r=(1-(1-z)t)^{-(1+w)z/(1-z)}.
\end{align*}
Since
\begin{align*}
\sum_{s\ge r}\binom{s-2}{r-2}z^{s-r}x^s
=\frac{x^r}{(1-zx)^{r-1}}
\qquad(r\ge2),
\end{align*}
it follows from the definition of $B_{s,1+w}(z)$ that
\begin{align*}
\sum_{s\ge0}B_{s,1+w}(z)x^s
&=(1-zx)\sum_{r\ge0}H_{r,1+w}(z)
\left(\frac{x}{1-zx}\right)^r\\
&=(1-zx)^{\frac{1+wz}{1-z}}
(1-x)^{-\frac{(1+w)z}{1-z}}\\
&=\exp\left(
\sum_{\ell\ge1}\frac{x^\ell}{\ell}
\left((1+w)(z+\cdots+z^{\ell-1})+wz^\ell\right)
\right),
\end{align*}
where the last equality is obtained by taking logarithms, expanding in powers of $x$, and then exponentiating.
Since every coefficient of $x^\ell$ in the exponent belongs to $\mathbb Q_{\ge0}[z,w]$,
the assertion is immediate.
\end{proof}
\begin{cor}\label{cor:preorder-positivity}
Suppose that $\widehat{\mathcal F}$ is of generalized preorder type.
Then $C_{M,P_M(\mathbf1+\mathbf u)}(z)\in\mathbb Q_{\geq0}[z,u_1,\ldots,u_n]$.
In particular, $\chi_{M,P_M(\mathbf y)}(q)$ is magic
positive for every $\mathbf y\in\mathbb Z_{>0}^n$.
\end{cor}
\begin{proof}
By Theorem~\ref{thm:preorder-snapper} and
\eqref{eq:preorder-local-factors}, we have
\begin{align*}
C_{M,P_M(\mathbf1+\mathbf u)}(z)=
\sum_{b\in D}
\prod_{i\in K}B_{b_i,1+u_i}(z)
\prod_{i\in[n]\setminus K}Q_{b_i,1+u_i}(z).
\end{align*}
Then the first assertion follows easily from
Theorem~\ref{thm:preorder-snapper} and Lemma 
\ref{lem:preorder-local-positive}.
The second follows by setting $u_i=y_i-1$ for all $i\in[n]$.
\end{proof}

\subsection{Weighted preorder polytopes}\label{Section-PreorderPolytope}
We first recall the construction of preorder polytopes by Athanasiadis and Chapoton~\cite{A-C-2026}. 
Let $\tau=([n],\leq_{\tau})$ be a preorder.
For each $i\in[n]$, let $\mathcal U_{\tau}(i)=\{j\in[n]:i\leq_{\tau}j\}$
denote the principal order filter generated by $i$. 
According to \cite[p.~10]{A-C-2026},
the preorder polytope $\mathcal Q_\tau$ is unimodularly
equivalent to the $\mathbf y$-generalized permutohedron
$\sum_{i=1}^n\Delta_{\{0\}\sqcup\mathcal U_\tau(i)}$ with dimension $n$; see \cite[Theorem~1.4]{A-C-2026}.
For research related to preorder polytopes, we refer to \cite{Athanasiadis-Ann,A-C-2026,Chapoton}.

Athanasiadis and Chapoton also proposed the following conjecture.
\begin{conj}[{\cite[Conjecture 4.8]{A-C-2026}}]\label{Conjecture-Preorder}
The Ehrhart polynomial $L_{\mathcal Q_{\tau}}(t)$ is magic positive for every preorder $\tau$. In particular, the $h^*$-polynomial $h_{\mathcal Q_{\tau}}^{*}(x)$ is real rooted.
\end{conj}
Let $M$ be the Boolean matroid on $E_0=\{0,1,\ldots,n\}$, and put $\widehat F_i=\{0\}\sqcup\mathcal U_\tau(i)$ for
each $i\in[n]$. Note that each $\widehat F_i$ is a flat of $M$ of rank at least two. By reflexivity and transitivity of $\leq_\tau$, we have 
\begin{align*}
  j\in\Lambda_i
  \Longleftrightarrow \widehat F_j\subseteq\widehat F_i
  \Longleftrightarrow \mathcal U_\tau(j)\subseteq\mathcal U_\tau(i)
  \Longleftrightarrow i\leq_\tau j
  \Longleftrightarrow j\in\mathcal U_\tau(i).
\end{align*}
Hence $\Lambda_i=\mathcal U_\tau(i)$. Since $\operatorname{rk}_M(A)=|A|$ for every $A\subseteq E_0$,
we therefore obtain
\begin{align*}
  \operatorname{rk}_M \left(\bigcup_{i\in J}\widehat F_i\right)-1
= \left|\{0\}\sqcup\bigcup_{i\in J}\mathcal U_\tau(i)\right|-1
 = \left|\bigcup_{i\in J}\mathcal U_\tau(i)\right|
 =|\Lambda(J)|
\end{align*}
for every nonempty $J\subseteq[n]$. Thus the multiset $\widehat{\mathcal F}
=\{\!\{\widehat F_1,\ldots,\widehat F_n\}\!\}$ is of generalized
preorder type with $K=[n]$ and equality in
\eqref{eq:preorder-flat-condition} for every nonempty
$J\subseteq[n]$.

The above construction suggests a natural generalization of
preorder polytopes. Given a preorder $\tau$ on $[n]$ and a vector
$\mathbf y=(y_1,\ldots,y_n)\in\mathbb Z_{>0}^n$, we define the \emph{weighted preorder polytope}
\begin{align*}
  \mathcal Q_\tau(\mathbf y)
  =
  \sum_{i=1}^n y_i\Delta_{\{0\}\sqcup\mathcal U_\tau(i)}.
\end{align*}
Note that $\mathcal Q_\tau(\mathbf1)$ is unimodularly equivalent
to $\mathcal Q_\tau$. For the total order $\tau=(1<\cdots<n)$,
the polytope $\mathcal Q_\tau(\mathbf y)$ is unimodularly
equivalent to the Pitman--Stanley polytope $\Pi_n(\mathbf y)$;
see \cite[Example~9.7]{P-2009} and \cite[Proposition~2.11]{A-F-M-2026-1}. 
More precisely, the unimodular equivalence is induced by the projection
\begin{align*}
  (x_0,x_1,\ldots,x_n)\mapsto(x_1,\ldots,x_n),
\end{align*}
whose restriction to the affine hull of $\mathcal Q_\tau(\mathbf y)$ has inverse $x\mapsto(\sum_{i=1}^n y_i-\sum_{i=1}^n x_i,x)$.
As a consequence of Corollary~\ref{cor:preorder-positivity}
and the above discussion, we obtain the magic positivity
of every weighted preorder polytope, thereby confirming Conjecture \ref{Conjecture-Preorder} and recovering the magic positivity of Pitman--Stanley
polytopes established by Avila, Ferroni and
Morales~\cite{A-F-M-2026-1}.
\begin{rem}
The magic positivity of weighted preorder polytopes was also
proved independently by Thawinrak~\cite[Theorem~1]{T-2026}.
\end{rem}

\section{Graph associahedra}\label{Section-GraphAssociahedra}
Graph associahedra were introduced by Carr and
Devadoss~\cite{C-D-2006} as a generalization of the
Stasheff associahedron and the Bott--Taubes cyclohedron. 
Let $G$ be a simple graph on the vertex set $[n]$.
The graphical building set $\mathcal B(G)$ of $G$ consists
of all nonempty subsets $I\subseteq[n]$ such that the induced
subgraph $G[I]$ is connected. With the above notation, Postnikov~\cite[Section~8.4]{P-2009}
realized the \emph{graph associahedron} associated with $G$
as the $\mathbf{y}$-generalized permutohedron
\begin{align*}
P_G=\sum_{I\in\mathcal B(G)}\Delta_I.
\end{align*}
For paths, cycles and complete graphs, we obtain realizations
of the associahedra, cyclohedra and permutohedra, respectively. 
Various properties of these polytopes have been studied
by Ardila, Reiner and Williams~\cite{A-R-W-2006},
Postnikov~\cite{P-2009}, Postnikov, Reiner and
Williams~\cite{P-R-W-2008}, and others
\cite{M-P-2015,C-L-P-2018,M-P-2017}.

It is natural to ask whether these polytopes are magic positive. In the case where $G$ is a forest, we can use
Corollary~\ref{cor:preorder-positivity} to obtain a result
somewhat stronger than the magic positivity of $P_G$. 
\begin{prop}\label{prop:forest-associahedra}
Let $G$ be a forest on $[n]$.
Then the $\mathbf y$-generalized permutohedron
\begin{align*}
  P_G(\mathbf y)
  =\sum_{I\in\mathcal B(G)}y_I\Delta_I
\end{align*}
is magic positive for every
$\mathbf y\in\mathbb Z_{>0}^{\mathcal B(G)}$.
\end{prop}
\begin{proof}
Let $M$ be the Boolean matroid on $[n]$ and put
\begin{align*}
  \widehat{\mathcal F}
  =\{\widehat F_1,\ldots,\widehat F_m\}
  =\{I\in\mathcal B(G):|I|\geq2\}.
\end{align*}
The case $\widehat{\mathcal F}=\emptyset$ is trivial,
since $E(G)=\emptyset$ and $P_G(\mathbf y)$ is a lattice point.
We may assume that $\widehat{\mathcal F}$ is nonempty.
Set $K=\{i\in[m]:|\widehat F_i|=2\}$ and note that
the members of $\widehat{\mathcal F}$ indexed by $K$
are precisely the edges of $G$.

From the definitions of $\Lambda(J)$ and $K$, we have
\begin{align*}
  \{\widehat F_j:j\in\Lambda(J)\cap K\}
  =E\left(\bigcup_{i\in J}G[\widehat F_i]\right)
\end{align*}
for every nonempty $J\subseteq[m]$.
Since $\bigcup_{i\in J}G[\widehat F_i]$ is a forest, it can be deduced that 
\begin{align*}
  |\Lambda(J)\cap K|=\left|E\left(\bigcup_{i\in J}G[\widehat F_i]\right)\right|
  \leq\left|\bigcup_{i\in J}\widehat F_i\right|-1
  =\operatorname{rk}_M
  \left(\bigcup_{i\in J}\widehat F_i\right)-1.
\end{align*}
Moreover, since each $G[\widehat F_i]$ is a tree, we have
\begin{align*}
  |\Lambda_i\cap K|
  =
  |\widehat F_i|-1
  =
  \operatorname{rk}_M(\widehat F_i)-1.
\end{align*}
Thus $\widehat{\mathcal F}$ is of generalized preorder type,
and the result now follows from
Corollary~\ref{cor:preorder-positivity}.
\end{proof}
For arbitrary simple graphs, we have the following sufficient condition for magic positivity. For convenience, we abbreviate $\widehat{\mathcal D}(M,P_G(\mathbf y))$ to $D$.
\begin{prop}\label{prop:graph-associahedra}
Let $G$ be a simple graph on $[n]$.
Then $P_G(\mathbf y)$ is magic positive for every
$\mathbf y\in\mathbb Z_{>0}^{\mathcal B(G)}$ satisfying
$y_I\geq\max\{1,|I|-2\}$ for every $I\in\mathcal B(G)$.
\end{prop}
\begin{proof}
Preserve the notation of the proof of Proposition~\ref{prop:forest-associahedra}.
Let $T$ be a spanning forest of $G$ and put $K=\{i\in[m]:\widehat F_i\in E(T)\}$.
By the same argument as in the proof of
Proposition~\ref{prop:forest-associahedra}, we have
\begin{align*}
  |J|
  \leq
  \operatorname{rk}_M
  \left(\bigcup_{i\in J}\widehat F_i\right)-1
\end{align*}
for every nonempty $J\subseteq K=\operatorname{supp}(\mathbf1_K)$.
By the dragon Hall--Rado conditions, $\mathbf1_K\in D$.
Let $c(G)$ denote the number of connected components of $G$.
Since $|K|=n-c(G)$ and every $a\in D$ satisfies
$|a|\leq n-c(G)$, the vector $\mathbf1_K$ is a basis of $D$.
The result now follows from
Corollary~\ref{cor:snapper-positivity}.
\end{proof}
In view of Proposition~\ref{prop:forest-associahedra}, it is natural to propose
the following conjecture, which has been verified for
all graphs on at most seven vertices.
\begin{conj}\label{conj:graph-associahedra}
For every simple graph $G$, the polytope $P_G(\mathbf y)$
is magic positive for every
$\mathbf y\in\mathbb Z_{>0}^{\mathcal B(G)}$.
\end{conj}
For each $i\in[m]$, the existence of a spanning tree of
$G[\widehat F_i]$ implies that there exists
$J\subseteq\Lambda_i$ with $\mathbf1_J\in D$ and
$|J|=\operatorname{rk}_M(\widehat F_i)-1$.
This suggests the following more general conjecture.
\begin{conj}\label{conj:matroid-magic-positivity}
Let $M$ be a matroid and
$\widehat{\mathcal F}
=\{\!\{\widehat F_1,\ldots,\widehat F_m\}\!\}$
a multiset of flats of $M$ of rank at least two.
Suppose that for every $i\in[m]$ there exists
$J\subseteq\Lambda_i$ such that $\mathbf1_J\in \widehat{\mathcal D}(M,P_M(\mathbf y))$
and $|J|=\operatorname{rk}_M(\widehat F_i)-1$.
Then $\chi_{M,P_M(\mathbf y)}(q)$ is magic positive
for every $\mathbf y\in\mathbb Z_{>0}^m$.
\end{conj}

\vspace{5pt}
\noindent\textbf{Acknowledgement.} 
Feihu Liu was partially supported by the Postdoctoral Fellowship Program and China Postdoctoral Science Foundation (Grant No. BX2026002). 
Xin-Bei Liu was supported by the Fundamental Research Funds for the Central Universities.
Chen Zhang was partially supported by the National Natural Science Foundation of China (Grant No. 12601634), and the Postdoctoral Fellowship Program and China Postdoctoral Science Foundation (Grant No. BX20250066).

\vspace{5pt}
\noindent\textbf{AI disclosure.}
ChatGPT (GPT-6 Astra) was used to perform computations
in support of Conjectures~\ref{conj:graph-associahedra}
and~\ref{conj:matroid-magic-positivity}, and to assist
with checking mathematical arguments and improving
the exposition of the paper.
The authors checked the correctness of the AI-generated
output and take full responsibility for all mathematical
content.

\end{document}